\documentclass[11pt]{article}
\usepackage[total={6in,9in}]{geometry}
\usepackage[tbtags]{amsmath}
\usepackage{amsfonts,amsthm,amssymb}
\usepackage{enumerate}
\usepackage[numbers,sort&compress]{natbib}
\usepackage[
  pdfauthor={},
  pdftitle={2-Factors with Many Cycles in Planar Cubic Bridgeless Graphs},
  pdfstartview=XYZ,
  bookmarks=true,
  colorlinks=true,
  linkcolor=blue,
  urlcolor=blue,
  citecolor=blue,
  linktocpage=true,
  hyperindex=true
]{hyperref}

\DeclareMathOperator{\dist}{dist}
\DeclareMathOperator{\odd}{odd}

\newtheorem{lem}{Lemma}[section]
\newtheorem{thm}[lem]{Theorem}
\newtheorem{mainthm}[lem]{Theorem}

\newtheorem{claim}{Claim}[lem]

\let\proofendmark\qed
\renewcommand{\proof}[1][\proofname]{%
  \par\begingroup\normalfont
  \pushQED{\proofendmark}%
  \noindent\textit{#1.}\enspace\ignorespaces}
\renewcommand{\qed}{%
  \popQED\par\endgroup}

\begin{document}

\title{2-Factors with many cycles in planar cubic bridgeless graphs}

\author{Lili Hao$^{a}$,\quad  Weihua He$^{b}$,\quad Weihua Yang$^{a,}$\footnote{Corresponding author. E-mail: ywh222@163.com; yangweihua@tyut.edu.cn}\\
\\ \small $^{a}$Department of Mathematics, Taiyuan University of Technology,\\
\small Taiyuan, Shanxi 030024, China\\
\small $^{b}$School of Applied Mathematics, Guangdong University of Technology,\\
\small Guangdong, Guangzhou 510006, China\\
}

\date{}
\maketitle

\noindent\emph{\textbf{Abstract.}}
In 2002, Diwan proved that every planar cubic bridgeless graph on at least six vertices has a disconnected 2-factor. In this paper, we prove his conjecture that for every positive integer $k$, every sufficiently large planar cubic bridgeless graph has a 2-factor with at least $k$ cycles.

\vskip 0.5cm
\noindent\emph{\textbf{Keywords.}} Planar cubic graph; 2-factor; perfect matching

\section{Introduction}
As in Diwan~\cite{Diwan2002}, all graphs considered in this paper are finite and undirected, with no loops but possibly with parallel edges. 
A cycle of length $k$ is called a \emph{$k$-cycle}.
Two parallel edges form a 2-cycle.
A \emph{chord} of a cycle $C$ is an edge not in $E(C)$ with both ends in $V(C)$.
A cycle with no chord is \emph{chordless}.
For a graph $G$, let $V(G)$, $E(G)$ and $c(G)$ denote its vertex set, edge set and number of components, respectively. 
For $v\in V(G)$, let $N_G(v)$ be its set of neighbors and $d_G(v)$ its degree, counting edges with their multiplicities. 
Let $K_n$ denote the complete graph of order $n$.
For $X\subseteq V(G)$, let $G[X]$ be the subgraph induced by $X$, $G-X=G[V(G)\setminus X]$ and $N_G(X)=(\bigcup_{v\in X}N_G(v))\setminus X$.
For $F\subseteq E(G)$, let $G-F$ be the graph obtained by deleting the edges of $F$. Write $G-v$ and $G-e$ when deleting a single vertex or edge.
For disjoint sets $X,Y\subseteq V(G)$, let $E_G(X,Y)$ be the set of edges with one end in $X$ and the other in $Y$. 
For $X\subseteq V(G)$, we call $E_G(X,V(G)\setminus X)$ the \emph{edge boundary} of $X$ and denote its size by $b_G(X)$.
For a subgraph $D$ of $G$, write $b_G(D)=b_G(V(D))$. 
For integers $p,q$, let $[p,q]=\{i\in\mathbb Z:p\le i\le q\}$.

An edge $e$ of $G$ is a \emph{bridge} if $c(G-e)>c(G)$. 
A graph is \emph{bridgeless} if it has no bridges and \emph{cubic} if every vertex has degree three. 
An edge is a bridge if and only if it lies on no cycle.
A \emph{cut} of a connected graph $G$ is a set $F\subseteq E(G)$ with $c(G-F)>1$. 
A cut $F$ is \emph{nontrivial} if every component of $G-F$ contains a cycle.
A cut is \emph{minimal} if no proper subset of it is a cut.
If $F$ is a minimal cut, then $G-F$ has exactly two components and $F$ is the edge boundary of the vertex set of either component.
For an integer $k\ge1$, a connected graph with at least two vertices is \emph{$k$-edge-connected} if every cut has size at least $k$.
A \emph{matching} $M$ of $G$ is a set of pairwise disjoint edges.
It is \emph{perfect} if it covers every vertex of $G$ and \emph{separating} if $c(G-M)>c(G)$.
A \emph{2-factor} is a spanning 2-regular subgraph. 
A connected 2-factor is a Hamiltonian cycle. 
In a cubic graph the 2-factors are precisely the graphs $G-M$ where $M$ is a perfect matching. Thus every cubic bridgeless graph has a 2-factor by Petersen's Theorem (see Theorem~\ref{thm:Petersen}).

There are arbitrarily large cubic bridgeless graphs in which every 2-factor is a Hamiltonian cycle~\cite{Diwan2002}. Diwan~\cite{Diwan2002} proved that every planar cubic bridgeless graph on at least six vertices has a disconnected 2-factor. He later proved that each edge of a 2-edge-connected planar cubic graph belongs to a cut of size two or is a chord of a cycle in some 2-factor~\cite{Diwan2022}.

Esperet et al.~\cite{Esperet2010} proved that a cubic bridgeless graph of order $n$ has at least $3n/4-10$ perfect matchings. Kardo\v{s} et al.~\cite{Kardos2009} and Chudnovsky and Seymour~\cite{Chudnovsky2012} obtained exponential lower bounds for fullerenes and planar cubic bridgeless graphs, respectively. 
We prove the following conjecture of Diwan~\cite{Diwan2002} concerning the number of cycles in a single 2-factor.

\begin{mainthm}\label{mainthm}
    For every positive integer $k$ there is an integer $n(k)$ such that every planar cubic bridgeless graph with at least $n(k)$ vertices has a 2-factor with at least $k$ cycles.
\end{mainthm}

For a cubic bridgeless graph $G$, let $\mu(G)$ be the maximum of $c(G-M)$ over all perfect matchings $M$ of $G$. 
In Section~\ref{sec:prelim} we show that the order of a connected planar cubic bridgeless graph $G$ with $\mu(G)<k$ and no nontrivial cut of size less than four is bounded in terms of $k$. 
The proof uses a partition of the vertex set of the dual graph based on a construction in~\cite{vanDenHeuvel2017}.
In Section~\ref{sec:proof} we consider cuts of size two and nontrivial cuts of size three and use Lemma~\ref{bounded} to prove Theorem~\ref{mainthm}.

\section{Preliminary results}\label{sec:prelim}

Let $\dist_G(u,v)$ be the length of a shortest $(u,v)$-path in $G$, or $\infty$ if no such path exists.
For $X,Y\subseteq V(G)$, let $\dist_G(X,Y)=\min\{\dist_G(x,y):x\in X,\ y\in Y\}$, where $\min\varnothing=\infty$.
When measuring distances, we identify a vertex with its singleton set and a subgraph with its vertex set.
For $X,Y\subseteq V(G)$, let $\dist_G(X,Y)=\min\{\dist_G(x,y):x\in X,\ y\in Y\}$, where $\min\varnothing=\infty$.
In contracting a connected set we delete loops and retain parallel edges.
For a connected plane graph $J$, let $\mathcal F(J)$ be its set of faces, including the outer face.
For $f\in\mathcal F(J)$, let $|f|$ denote the length of its boundary walk, counting each edge as often as it occurs.
A face of length $k$ is called a \emph{$k$-face}.
A \emph{plane triangulation} is a plane graph in which the boundary of each face is a triangle.

We recall four results used in the proof of Theorem~\ref{mainthm}.

\begin{thm}[Petersen~\cite{Petersen1891}]\label{thm:Petersen}
    Every cubic bridgeless graph has a perfect matching.
\end{thm}

A component is \emph{odd} or \emph{even} if its order is odd or even, respectively. Let $\odd(G)$ be the number of odd components of $G$.
A nonempty graph $G$ is \emph{factor-critical} if $G-v$ has a perfect matching for every $v\in V(G)$. 

\begin{thm}[Tutte~\cite{Tutte1947}]\label{thm:Tutte}
    A graph $G$ has a perfect matching if and only if $\odd(G-S)\le |S|$ for every $S\subseteq V(G)$.
\end{thm}

\begin{thm}[Hall~\cite{Hall1935}]\label{thm:Hall}
    Let $G$ be a bipartite graph with bipartition $(X,Y)$. Then $G$ has a perfect matching if and only if $|X|=|Y|$ and $|N_G(S)|\ge |S|$ for every $S\subseteq X$.
\end{thm}

\begin{thm}[Four-color Theorem, see Robertson et al.~\cite{Robertson1997}]\label{thm:fourcolor}
    Every planar graph has a proper vertex coloring with at most four colors.
\end{thm}

Let $T$ be a plane triangulation with dual $G$. 
Given a proper 4-coloring of $T$, color two color classes red and the other two blue. Then both colors occur on each facial triangle. 
In any such coloring, each facial triangle has exactly one edge with ends of the same color. 
The duals of these edges form a perfect matching of $G$.
Conversely, let $M$ be a perfect matching of $G$.
Color each vertex of $T$ red if it lies inside an even number of cycles of $G-M$ and blue otherwise.
Since each edge of $T$ crosses only its dual, its ends have the same color if and only if its dual belongs to $M$.
For this correspondence see Penaud~\cite{Penaud1975}, K\"undgen et al.~\cite{Kundgen2000} and Diwan~\cite{Diwan2022}.

\begin{lem}\label{equality}
    Let $G$ be a 3-edge-connected cubic graph in which every cut of size three isolates a vertex. 
    Let $A\subseteq V(G)$ with $|A|\ge2$ and $|V(G-A)|$ even. 
    Let $F\subseteq E(G-A)$ with $b_G(A)+2|F|\le6$. 
    If $G-A-F$ has no perfect matching, then $b_G(A)+2|F|=6$ and $G-A-F$ is bipartite with parts $P,Q$, where $|Q|=|P|+2$. 
    All edges from $A$ to $V(G)\setminus A$ end in $Q$, and $F\subseteq E(G[Q])$.
\end{lem}

\proof
By Theorem~\ref{thm:Tutte} and parity, there is a set $P\subseteq V(G)\setminus A$ such that $(G-A-F)-P$ has $q\ge |P|+2$ odd components $C_1,\ldots,C_q$.
Since $G$ is 3-edge-connected,
\begin{equation*}
 3(|P|+2)\le3q\le\sum_{i=1}^q b_G(C_i)\le3|P|+b_G(A)+2|F|\le3(|P|+2).
\end{equation*}
Equality holds throughout. 
Each $C_i$ has $b_G(C_i)=3$ and its complement contains $A$, so it is a single vertex. Let $Q$ consist of these vertices.
All three edges at each vertex of $P$ join it to $Q$ and none belongs to $F$.
All edges from $A$ to $V(G)\setminus A$ end in $Q$, and $F\subseteq E(G[Q])$.
If there is an even component, it has no edge to the rest of $G$, contrary to connectivity.
Hence $P,Q$ are the required parts.
\qed

The following lemma is the main step in the proof of Theorem~\ref{mainthm}.

\begin{lem}\label{bounded}
    For every integer $k\ge2$ there is an integer $n_0(k)\ge12$ such that every connected planar cubic bridgeless graph $G$ with $\mu(G)<k$ and no nontrivial cut of size less than four has at most $n_0(k)$ vertices.
\end{lem}

\setcounter{claim}{0}
\proof
Let $k\ge2$ and let $G$ satisfy the hypotheses of the lemma.
We may assume that $|V(G)|>12$. Fix a plane embedding of $G$.
We first obtain an upper bound on $|V(G)|$ in terms of $k$ and the number of 5-faces.

Since $G$ is cubic, $b_G(X)=|X|+2c(G[X])$ whenever $G[X]$ is a forest.
Thus every minimal cut of size at most three isolates a vertex, since one side induces a tree. Hence $G$ is 3-edge-connected. 
It is simple and triangle-free, since $b_G(X)\le3$ if $X$ consists of two vertices joined by parallel edges or the vertices of a triangle. 
If $0<b_G(X)\le5$, both $G[X]$ and $G-X$ are connected, as two components require at least six edges. 
Every nontrivial cut of size four is minimal, since otherwise it contains a nontrivial cut of smaller size. 
It is also a matching. If two cut edges have a common end, the third edge at that vertex and the other two cut edges form a cut of size three with at least two vertices on each side, a contradiction.

The dual $T$ of $G$ is a simple triangulation of the sphere. 
Every triangle is facial, as a separating triangle gives a cut of size three isolating no vertex. 
Thus the neighbors of each vertex induce a cycle in their cyclic order. 
We identify each face of $G$ with its boundary cycle and the corresponding vertex of $T$, and each facial triangle of $T$ with the corresponding vertex of $G$. 
A chordless 4- or 5-cycle of $T$ separates the triangles into two sets.  
The resulting cut in $G$ is a matching since no triangle uses two edges of the cycle.

\begin{claim}\label{four}%
    The number of 4-cycles of $G$ is at most $18(\mu(G)-1)$.
\end{claim}

\proof
Every 4-cycle is facial, since vertices on both sides require at least six edges to the cycle. 
In a proper edge coloring with three colors each 4-cycle has two opposite edges of one color. 
Some color class $M$ thus contains opposite edges of at least a third of the 4-cycles.
Two such cycles with a common vertex share the edge of $M$ there.
As each edge is on only two faces, each such cycle shares a vertex with at most two others. 
A maximal family of disjoint cycles among these therefore has size $s$ at least a ninth of the total number of 4-cycles.

Contract each of the chosen 4-cycles to a single vertex and delete the remaining edges of $M$. 
Each new vertex has degree four, since none of the four edges with exactly one end on the corresponding 4-cycle belongs to $M$.
By Euler's formula each component has two more faces than vertices of degree four. As all degrees are even, color the faces of each component properly black and white.
In each component pair the edge ends around the faces of a color used on at least half the faces.
At each contracted face, add back the two opposite edges corresponding to this pairing. 
Distinct faces of the chosen color give distinct cycles of the resulting 2-factor, since the two passages at a contracted face are disjoint. 
Summing over the components gives $\mu(G)\ge1+s/2$.
\qed

\begin{claim}\label{radius}%
    Every vertex of $T$ is at distance at most $8k$ from a vertex of degree different from six.
\end{claim}

\proof
For $u\in V(T)$ and $r\ge0$, let $B_T(u,r)$ be the subgraph of $T$ induced by the vertices at distance at most $r$ from $u$.
Suppose every vertex of $B_T(u,8k)$ has degree six in $T$.
We construct a perfect matching $M$ of $G$ such that $G-M$ has at least $k$ cycles.
Choosing an edge of $T$ means including its dual in $M$, thereby covering the two incident triangles.

If $B_T(u,6k)$ contains a chordless 4-cycle, let $C$ be one. 
Otherwise we show that $B_T(u,5k-3)$ contains a chordless 5-cycle $C$. By Euler's formula there is a vertex $w$ of $T$ with $d_T(w)\ne6$. On a shortest $(u,w)$-path in $T$ take the $k$ vertices at distances $0,5,\ldots,5(k-1)$ from $u$. For each such vertex $v$ let $p_0,\ldots,p_5$ be its neighbors in order and $q_i$ the third vertex on $p_ip_{i+1}$ opposite $v$, with indices modulo six. All lie in $B_T(u,5k-3)$.

Since the $p_i$ induce a cycle, $q_i$ is not adjacent to $v$. 
If $q_i$ is adjacent to a further $p_j$, one of $p_i,p_{i+1}$ is nonadjacent to $p_j$ and forms a chordless 4-cycle with $v,q_i,p_j$.
Hence the $q_i$ are distinct. 
In the 6-cycle induced by the neighbors of $p_i$, $q_{i-1},q_i$ are separated by one vertex and so are nonadjacent.
Also, if $q_iq_{i+2}$ is an edge, it gives a chordless 4-cycle through $p_{i+1},p_{i+2}$, a contradiction.

Suppose the six $q_i$ are independent for each $v$.
Contract each $v$ together with its $p_i$ and $q_i$. 
These sets are disjoint since the chosen vertices are pairwise at distance at least five. 
Apply Theorem~\ref{thm:fourcolor} and assign red to two color classes and blue to the other two. 
Give each contracted set its resulting color and then change the color of each $p_i$.
Every triangle at $p_i$ contains $v$ or one of $q_{i-1},q_i$, all of the color opposite to that of $p_i$. 
A triangle avoiding all the $p_i$ also avoids the chosen centers and contains at most one $q_i$ from each contracted set. 
Its three vertices therefore correspond to three distinct, pairwise adjacent vertices in the contracted graph. 
These vertices have distinct colors in the proper 4-coloring.
Hence both red and blue occur on every triangle.
Since the ends of each $vp_i$ have different colors, the complementary 2-factor contains the $k$ facial cycles of $G$ corresponding to the chosen centers, a contradiction.

After renumbering, we may assume $q_0q_3$ is an edge for some $v$.
Then $C=vp_1q_0q_3p_3v$ is a chordless 5-cycle.

Let $\ell=|E(C)|$.
Choose a side of $C$, taking the side containing $p_2$ if $\ell=5$.
For each vertex $x$ of the current boundary cycle, let $t(x)$ be the number of facial triangles incident with $x$ in the region under consideration.
Since $d_T(x)=6$, the number on the other side is $6-t(x)$.
Thus $2\le t(x)\le4$, since a single triangle on either side gives a chord.
If $\ell=5$, then $t(v)=2$ and $t(p_1)=t(p_3)=4$, since the triangles on the other side at $p_1$ are $vp_0p_1,p_0p_1q_0$ and those at $p_3$ are $vp_3p_4,p_3p_4q_3$.

Let $a,x,b$ be consecutive on the boundary with $t(x)=2$.
The two triangles at $x$ are $axz,bxz$ for some interior vertex $z$, since the boundary is chordless.
Remove them from the region and replace the $(a,b)$-path $axb$ by the $(a,b)$-path $azb$.
In the remaining region $t(z)=4$ since $d_T(z)=6$, and $t(a)$ and $t(b)$ each decrease by one.
All other boundary values are unchanged.
The vertex $x$ is now outside the region and cannot recur.
Suppose the new cycle has a chord.
It must join $z$ to a fourth vertex of the old cycle.
For $\ell=5$, if $z$ is not adjacent to the fifth vertex, that vertex, its two neighbors on the old cycle and $z$ induce a 4-cycle in $B_T(u,6k)$, a contradiction.
The distance estimate below ensures that the four vertices lie in this ball.
Thus in either case the neighbors of $z$ contain the old cycle, whereas they induce a 6-cycle, a contradiction.

In one round we replace each position at most once.
Since $xz$ is an edge, the maximum distance from $u$ increases by at most one.
Even allowing $k-1$ rounds, this distance is at most $6k+k-1<8k$ for $\ell=4$ and $5k-3+k-1<6k$ for $\ell=5$.
Thus the preceding argument applies at every replacement below.

If possible, choose a shortest path in $C$ with distinct ends $x,y$ such that $t(x)=t(y)=2$ and $t(z)=3$ for every internal vertex $z$.
Replace its vertices in order from $x$ up to but excluding $y$.
Each internal vertex has value two at its turn, and $t(y)$ drops to one, a contradiction.
If $t(x)=2$ and all other values are three, replace $x$ first.
The ends of the path $C-x$ now have value two and its internal vertices still have value three, so the same argument applies.
Each argument takes at most one round.
On the other side of $C$ the same argument applies with four in place of two.
Hence, on omitting vertices with $t(x)=3$, those with $t(x)=2$ and those with $t(x)=4$ alternate in cyclic order.
In particular, if $\ell=5$, then $\{t(q_0),t(q_3)\}=\{2,3\}$ on the side containing $p_2$.

Suppose first that $t(x)\ne3$ for some $x\in V(C)$.
These vertices divide $C$ into subpaths, each with one end of value two and the other of value four.
Using the values at the start of a round, replace first the vertices of value two, then the internal vertices of each subpath in order from its end of value two, and finally the vertices of value four.
If initially $t(x)=j$, then $j-2$ neighboring positions are replaced before $x$ and $4-j$ after it.
Thus $t(x)=2$ at its turn, and the vertex $z$ replacing $x$ has $t(z)=4-(4-j)=j$ at the end of the round.

Make $k-2$ such rounds on the chosen side of $C$.
Together with $C$ this gives $k-1$ disjoint cycles, since no replaced vertex recurs.
Choose all their edges.
Between consecutive cycles there are $2\ell$ triangles, two for each replacement, and $2\ell$ boundary edges.
No triangle contains two such edges since the cycles are disjoint and chordless.
Thus each triangle between the cycles is covered once.
The cycles separate the sphere into $k$ regions, each containing a triangle.
Once the matching is completed at both ends, no edge of $G-M$ joins different regions, so $c(G-M)\ge k$.

Suppose next that $t(x)=3$ for all $x\in V(C)$.
Then $\ell=4$.
Write $C=x_0x_1x_2x_3x_0$, with indices modulo four.
Let $z_i$ be the third vertex on $x_ix_{i+1}$ on the chosen side.
Since $t(x_{i+1})=3$, $z_i$ and $z_{i+1}$ are distinct and adjacent.
If $z_i=z_{i+2}$, its neighbors contain $C$.
If $z_iz_{i+2}$ is an edge, the neighbors of $z_{i+1}$ contain the 4-cycle $z_ix_{i+1}x_{i+2}z_{i+2}z_i$.
Both are impossible since the neighbors of each $z_i$ induce a 6-cycle.
Thus the $z_i$ form a chordless 4-cycle.
The triangles $x_ix_{i+1}z_i$ and $x_{i+1}z_iz_{i+1}$ fill the region between the cycles, three at each $z_i$.
Hence $t(z_i)=3$ in the remaining region.

Repeating this construction gives 4-cycles $C_0=C,C_1,\ldots,C_{2k}$ in $B_T(u,8k)$.
For $r\in[1,2k]$, the vertex at position $i$ in $C_r$ is adjacent to those at positions $i,i+1$ in $C_{r-1}$, with positions taken modulo four.
For $0\le j\le k$, color positions $-j,1-j$ in $C_{2j}$ blue and the other two red.
For $0\le j<k$, color only position $-j$ in $C_{2j+1}$ red and the other three blue.
The red vertex in $C_{2j+1}$ is adjacent to both blue vertices in each of $C_{2j}$ and $C_{2j+2}$.
For $r\in\{2j,2j+2\}$, in the region between $C_{2j+1}$ and $C_r$, the two edges joining blue vertices in $C_{2j+1}$ are opposite red vertices in $C_r$.
The edges joining two blue or two red vertices in $C_r$ are opposite a red or a blue vertex, respectively.
Thus every triangle in the regions between consecutive cycles has both colors.
Choose all edges in these regions, including their boundary edges, with ends of the same color.
This covers each triangle in these regions once.
The red vertex in $C_{2j+1}$ has six blue neighbors for $0\le j<k$, so the $k$ corresponding facial cycles belong to $G-M$ once the matching is completed.

It remains to complete the matching in the two end regions.
For either end region, evaluate $t(x)$ in that region and let $X$ consist of its triangles, viewed as vertices of $G$.
Let $U$ be the ends in $X$ of the chosen cut edges.
In the first case $|U|=\ell$, since all cut edges are chosen and form a matching.
Since each round preserves the values at corresponding positions, the values at the two ends are $j$ and $6-j$ for each initial value $j$, even when $k=2$ and both boundaries are $C$.
Thus each end has a vertex with $t(x)=4$ and at least $\ell-3$ with $t(x)=2$.
The latter give distinct edges of $G[U]$, one for each corresponding pair of consecutive cut edges.
In the second case $\ell=4$ and $t(x)=3$ throughout both boundaries.
The two chosen edges on each of $C_0$ and $C_{2k}$ are opposite, so $|U|=2$.
Since $G$ is cubic and $b_G(X)=\ell$, we have $|X|\equiv\ell\equiv |U|\pmod2$.
For $A=(V(G)\setminus X)\cup U$ we have $|A|\ge2$ and \begin{equation*} b_G(A)=(\ell-|U|)+2|U|-2|E(G[U])|\le6. \end{equation*}
If $G[X]-U$ has no perfect matching, Lemma~\ref{equality} with $F=\varnothing$ implies that $N_G(A)$ is independent.
Choose a boundary vertex $x$ with $t(x)=4$ in the first case and any boundary vertex $x$ in the second.
Number the $t(x)$ triangles consecutively around $x$ within the region, starting with the triangle on a chosen boundary edge at $x$.
By chordlessness only the first and last contain a boundary edge.
The first belongs to $U$.
If $t(x)=4$, the fourth also belongs to $U$.
If $t(x)=3$, the third has a neighbor outside $X$ across the unchosen boundary edge.
Thus in either case the second and third triangles give adjacent vertices of $N_G(A)$, a contradiction.

The cut edges are fixed in advance, just once on $C$ when $k=2$ in the first case. No triangle belongs to both end regions, so we can complete $M$ independently at both ends, contrary to $\mu(G)<k$.
\qed

For a connected plane graph $J$, Euler's formula gives
\begin{equation}\label{euler}
 \sum_{f\in\mathcal F(J)}(6-|f|)=12+2\sum_{v\in V(J)}(d_J(v)-3).
\end{equation}

\begin{claim}\label{contraction}
Contract disjoint connected sets of $G$ to obtain $J$.
Let $a$ be the sum of the degrees of the new vertices and $b$ the number of 5-faces avoiding them.
Then $|V(J)|$ is bounded in terms of $k,a,b$.
\end{claim}

\proof
We may assume $|V(J)|>1$.
Every cut of $J$ is a cut of $G$.
Contracting spanning trees in the given embedding preserves the cyclic orders at all other vertices.
Hence faces avoiding the new vertices are unchanged.
Mark all faces incident with a new vertex and all faces of length different from six.
By Claim~\ref{four} at most $a+b+18(k-2)$ faces have length less than six.
Since $J$ has minimum degree at least three, \eqref{euler} gives $\sum_{f\in\mathcal F(J),\,|f|>6}(|f|-6)\le 6(a+b+18(k-2))$.
Hence the sum of the lengths of the marked faces is at most a constant depending only on $k,a,b$.

Suppose an unmarked face has no marked face within distance $8k$ in the dual of $J$.
Every edge of an unmarked face is an original edge of $G$.
If the face across it is also unmarked, the two faces and their common edge are unchanged.
By induction on $i$, every vertex at distance $i\le8k$ from the corresponding vertex of $T$ represents an unmarked face of $J$ within dual distance $i$ of the given face.
Thus all these vertices have degree six, contrary to Claim~\ref{radius}.
Thus every unmarked face is within dual distance $8k$ of a marked face.
Choose a shortest path to a nearest marked face and follow it in reverse.
The first step uses a boundary edge of that face and each later step has at most six choices.
This gives an upper bound on $|\mathcal F(J)|$ depending only on $k,a,b$.
By Euler's formula and the minimum degree condition, $|V(J)|\le2|\mathcal F(J)|-4$.
\qed

By Claim~\ref{contraction} with $J=G$, it suffices to show that the number of 5-faces is bounded in terms of $k$.
We first consider cuts contained in perfect matchings.

\begin{claim}\label{count}
Let $U\subseteq X\subseteq V(G)$, $|U|\ge2$, and let $a=b_G(X)$.
Suppose all edges from $X$ to $V(G)\setminus X$ have an end in $U$, $H=G[X]-U$ has even order and $S\subseteq V(H)$ satisfies $q=\odd(H-S)>|S|$.
Let $P=U\cup S$, $p=|E(G[P])|$ and let $W$ consist of the isolated vertices of $H-S$.
Then $|P|+|W|$ is bounded in terms of $k$ and $|U|$.
If $S$ is maximal under inclusion subject to $\odd(H-S)>|S|$, then every component of $H-S$ is factor-critical.
\end{claim}

\proof
Let $\mathcal D$ be the set of nonsingleton components of $H-S$.
All edges from a component of $H-S$ to its complement end in $P$.
Counting degrees at $P$ and using $c(H-S)\ge q\ge |S|+2$ by parity, we obtain
\begin{equation}\label{degree}
    \begin{split}
    2p+\sum_{D\in\mathcal D}(b_G(D)-3)
    &=3|U|-a-3(c(H-S)-|S|)\\
    &\le 3|U|-a-6 .
    \end{split}
\end{equation}
For $D\in\mathcal D$ we have $b_G(D)\ge4$, since its complement contains $U$.
Thus $b_G(D)\le4(b_G(D)-3)$.
Contract the components in $\mathcal D$ and those of $G-X$.
By~\eqref{degree} the sum of the new degrees is at most $4(3|U|-a-6)+a$.
Each 5-face avoiding the new vertices uses an edge of $G[P]$, since $W$ is independent.
There are at most $2p$ such faces, so Claim~\ref{contraction} gives the required bound on $|P|+|W|$.

Suppose $S$ is maximal.
If there is an even component, adding one of its vertices to $S$ increases $q$ by at least one, contrary to the choice of $S$.
Thus all components are odd.
Let $D$ be one of them and let $v\in V(D)$.
If $D-v$ has no perfect matching, Theorem~\ref{thm:Tutte} and parity give a set $S^{\prime}$ with $\odd(D-v-S^{\prime})\ge|S^{\prime}|+2$.
Adding $S^{\prime}\cup\{v\}$ to $S$ increases $q$ by at least $|S^{\prime}|+1$, contrary to the choice of $S$ as maximal under inclusion.
\qed

The matchings in the following claim need not be pairwise edge-disjoint.

\begin{claim}\label{several}
    For positive integers $m,t$ there is an integer $n=n(k,m,t)$ with the following property.
    Let $M_1,\ldots,M_n$ be matchings of $G$, not necessarily distinct, each of size at most $m$ and contained in a perfect matching of $G$.
    Then some perfect matching of $G$ contains $M_i$ for at least $t$ distinct indices $i$.
\end{claim}

\proof
We may assume $t\ge2$, since $n=1$ suffices for $t=1$.
For each $i\in[1,n]$, let $X_i$ consist of the faces incident with an end of an edge of $M_i$, viewed as vertices of $T$.
Thus $|X_i|\le6m$.
Choose a perfect matching containing $M_i$ and let $\chi_i$ be the corresponding red and blue coloring of $V(T)$.
By Claim~\ref{count} we can choose a positive integer $r=r(k,m,t)$ such that $3|S|\le r$ whenever that claim applies with $X=V(G)$ and $2\le |U|\le2mt$.

Partition $V(T)$ successively into connected sets so that the earlier sets adjacent to any remaining component $C$ are pairwise adjacent.
There are at most three, since any four of them together with $C$ give a $K_5$ minor.
Choose one, two or three vertices of $C$ so that each earlier set adjacent to $C$ has a neighbor among them.
Form the next set from these vertices by joining one of them to each of the others by a shortest path in $C$.
The condition is preserved since the new set is adjacent to all earlier sets adjacent to $C$.

Let $B_i$ consist of the vertices $w$ of $T$ for which there is a $(v,w)$-path of length at most $r$ from some $v\in X_i$ that avoids all sets earlier than the set of $w$.
For fixed $v$, consider an initial segment of such a path from $v$ and let $C$ be the earliest set containing a vertex of this segment.
Since the segment avoids all earlier sets, it lies in the component from which $C$ was chosen.
If the next vertex lies in a set $D$ earlier than $C$, then $D$ is one of at most three such sets adjacent to this component.
As the segment grows, the earliest set changes at most $r$ times and finally contains $w$.
Thus there are at most $1+3+\cdots+3^r$ possibilities for the set of $w$.

The path lies in the component from which the set of $w$ is chosen.
Any two possible ends on the same shortest path used to form that set are therefore at most $2r$ edges apart along it.
There are at most two such shortest paths, counting a singleton as a path of length zero.
Since $|X_i|\le6m$, we get $|B_i|\le d=12m(2r+1)(1+3+\cdots+3^r)$.
For sufficiently large $n$ we can choose $t$ distinct indices such that the corresponding sets $B_i$ have the same pairwise intersection $Z$ and the colorings $\chi_i$ agree on $Z$.
We prove this by induction on $d$ for arbitrary sets $B_1,\ldots,B_n$ of size at most $d$, each with its own red and blue coloring.
For $d=0$ it suffices to take $n=t$ and $Z=\varnothing$.
For $d\ge1$ let $h$ be given by induction for $d-1$ and take $n\ge(t-1)(2dh+1)$.
Choose $I\subseteq[1,n]$ maximal subject to $B_i\cap B_j=\varnothing$ for distinct $i,j\in I$.
If $|I|\ge t$, take any $t$ indices in $I$ and put $Z=\varnothing$.
Otherwise, by maximality, each $B_j$ with $j\notin I$ contains a vertex of $\bigcup_{i\in I}B_i$.
This union has at most $d(t-1)$ vertices and $n-|I|\ge2d(t-1)h$, so some vertex $v$ occurs with the same color in $B_j$ for at least $h$ distinct indices $j\notin I$.
For $h$ such indices $j$, apply induction to the sets $B_j\setminus\{v\}$ with the colors given by $\chi_j$, retaining all indices even when some sets coincide.
If $Z^{\prime}$ is the resulting common pairwise intersection, take $Z=Z^{\prime}\cup\{v\}$, since the chosen colorings agree at $v$.

For distinct chosen indices $i,j$, every $(x,y)$-path of length at most $r$ with $x\in X_i$ and $y\in X_j$ contains a vertex of $Z$.
Indeed, choose $w$ on the path so that the path avoids all sets earlier than the set of $w$.
The subpaths from $x$ and $y$ to $w$ have length at most $r$, so $w\in B_i\cap B_j=Z$.
Paths of length zero give $X_i\cap X_j\subseteq Z$.
Use the common colors on $Z$ and $\chi_i$ on each chosen $X_i\setminus Z$.
At a common end of $M_i$ and $M_j$ the three incident faces lie in $Z$, so the matchings use the same edge there.
Thus the union $M$ of the chosen matchings is a matching.

Let $U$ be the set of ends of $M$.
Suppose $G-U$ has no perfect matching.
By Theorem~\ref{thm:Petersen}, $U\ne\varnothing$.
Since $2\le|U|=2|M|\le2mt$ and $G-U$ has even order, Theorem~\ref{thm:Tutte} and Claim~\ref{count} with $X=V(G)$ give a set $S\subseteq V(G-U)$ with $\odd(G-U-S)>|S|$ and $3|S|\le r$.
The faces outside $Z$ incident with vertices of $S$ induce a subgraph of $T$ on at most $3|S|\le r$ vertices.
If a component contains vertices of $X_i\setminus Z$ and $X_j\setminus Z$ for distinct chosen indices $i,j$, it gives a path of length at most $r-1$ between them avoiding $Z$, a contradiction.

On a component containing a vertex of a chosen $X_i\setminus Z$ use $\chi_i$.
On any other component use any chosen coloring.
The vertices outside $Z$ of each facial triangle corresponding to a vertex of $S$, if any, lie in one component.
As the colorings agree on $Z$, each such triangle retains one of these colorings.

Color the remaining faces arbitrarily.
Let $F$ consist of the edges whose incident faces have the same color.
Every vertex has degree one or three in $(V(G),F)$, with degree one on $S\cup U$.
Since $M\subseteq F$ covers $U$, no edge of $F$ joins $U$ to its complement.
Summing the degrees in $(V(G),F)$ over each odd component of $G-U-S$ shows that an odd number of edges of $F$ join it to $S$.
Each vertex of $S$ is incident with only one edge of $F$, contrary to $\odd(G-U-S)>|S|$.
A perfect matching of $G-U$ together with $M$ proves the claim.
\qed

\begin{claim}\label{small}
The number of nonempty cuts of the form $E_G(X,V(G)\setminus X)$ that have size at most eight and are contained in some perfect matching of $G$ is bounded in terms of $k$.
\end{claim}

\proof
If $E_G(X,V(G)\setminus X)\subseteq M$ for a perfect matching $M$, then $X$ is a union of vertex sets of cycles of $G-M$.
Pairing the nonempty proper unions with their complements gives at most $2^{c(G-M)-1}-1<2^{k-2}$ distinct nonempty edge boundaries in $M$.
If there were $n(k,8,2^{k-2})$ distinct such cuts, Claim~\ref{several} would give a perfect matching containing at least $2^{k-2}$ of them, a contradiction.
\qed

We use the following notation for cuts of sizes four and five in Claims~\ref{ordinary}--\ref{pentagon}.

Let $a\in\{4,5\}$ and suppose that the edge boundary of $X\subseteq V(G)$ is a nontrivial cut of size $a$ whose edges form a matching.
Let $U$ be the set of ends of the cut edges in $X$ and suppose that $H=G[X]-U$ has no perfect matching.
Its order is even since $|X|\equiv a\pmod2$ and $|U|=a$.
By Theorem~\ref{thm:Tutte}, choose $S$ with $\odd(H-S)>|S|$, of minimum size if $a=4$ and maximal under inclusion if $a=5$.
Use the notation of Claim~\ref{count}.
By that claim we may fix an integer $B=B(k)\ge1$ such that $|P|+|W|\le B$ for all such choices in both cases.
By~\eqref{degree}, $3(c(H-S)-|S|)\le2a$.
For $a=4$ this gives $c(H-S)=q=|S|+2$.
For $a=5$, since $S$ is maximal under inclusion, Claim~\ref{count} gives $c(H-S)=q$, and again $q=|S|+2$ by parity.

Let $D_1,\ldots,D_s$ be the nonsingleton components of $H-S$, with $a_j=b_G(D_j)$.
Contract $G-X$ to $y$ and each $D_j$ to $d_j$ to obtain $J$.
Apart from the $p$ edges in $G[P]$, all edges join $P$ to $W\cup\{y,d_1,\ldots,d_s\}$.
We have $N_J(y)=U$, each $a_j$ is odd and at least five, and
\begin{equation}\label{side}
 2p+\sum_{j=1}^s(a_j-3)=2a-6.
\end{equation}

\begin{claim}\label{ordinary}
Let $J$ be a 3-edge-connected plane graph with distinct vertices $y,d_1,\ldots,d_s$, where $s\ge0$, and let $a=d_J(y)$.
Suppose all other vertices have degree three and induce a graph with no cycle of length less than five.
Suppose further that deleting $p$ edges makes $J$ bipartite.
Let $h$ be the number of 2-faces and $g$ the number of faces of length at most four avoiding all $d_j$.
Then each face counted by $g$ contains $y$ and $a\ge g\ge a+3-p-3s-h$.
\end{claim}

\proof
Since $J$ has no bridge, no facial walk repeats an edge.
Thus each face of length at most four contains a cycle and hence $y$ or some $d_j$.
In particular $g\le a$.
Let $a_j=d_J(d_j)$.
There are at most $g+\sum_{j=1}^s a_j$ faces of length at most four.
Every odd facial walk uses a deleted edge, so there are at most $2p$ odd faces.
Counting two for each face of length at most four, two more for each 2-face and one more for each odd face, we obtain by~\eqref{euler}
\begin{equation*}
 6+2a+2\sum_{j=1}^s(a_j-3)
 \le 2\Bigl(g+\sum_{j=1}^s a_j\Bigr)+2h+2p .
\end{equation*}
This gives the required inequality.
\qed

Returning to the contraction in~\eqref{side}, every cut of $J$ is a cut of $G$, and deleting the $p$ edges in $G[P]$ makes $J$ bipartite.
Thus Claim~\ref{ordinary} applies whenever $G[P\cup W]$ has no 4-cycle.
We use $g,h$ as in that claim.
In this particular graph $J$ every 2-face is incident with some $d_j$, since $G[P\cup W]$ is simple and the edges at $y$ have distinct other ends.

\begin{claim}\label{fourcut}
The number of nontrivial cuts of size four in $G$ is bounded in terms of $k$.
\end{claim}

\proof
By Claim~\ref{small} it suffices to consider a nontrivial cut of size four contained in no perfect matching.
For some side $X$ of the cut, $G[X]-U$ has no perfect matching, where $U$ is the set of ends of the cut edges in $X$.
Otherwise the cut, itself a matching, extends to a perfect matching of $G$ by matching the remaining vertices on each side.
Use the notation preceding Claim~\ref{ordinary} with $a=4$.
By~\eqref{side} either $s=0,p=1$ or $s=1,p=0,a_1=5$.

Suppose $G[P\cup W]$ contains no 4-cycle.
Claim~\ref{ordinary} excludes $s=0$ as then $g\ge6$.
Thus $s=1$.
Write $d=d_1$.
Since $|W|=|S|+1$, we have $|N_J(R)\cap W|>|R|$ for every nonempty $R\subseteq S$.
Otherwise $H-(S\setminus R)$ has at least $|S\setminus R|+1$ isolated vertices in $W$, contrary to the choice of $S$ with minimum size.

In particular each vertex of $S$ has at least two neighbors in $W$.
Thus a multiple edge at $d$ is a double edge to a vertex of $U$.
Let $t$ be the number of these vertices.
Since $d_J(d)=5$, we have $t\le2$, and $h\le t$ since each double edge gives at most one 2-face.
If $t>0$, both faces at each of the $t$ corresponding edges at $y$ contain $d$.
Of the four consecutive pairs at $y$, at most $3-t$ avoid all these edges.
Hence $g\le3-t$, contrary to $g\ge4-h$.

Thus $J$ is simple.
Apply Claim~\ref{ordinary} with $d$ and $y$ interchanged.
Since $d_J(d)=5$, $s=1$ and $p=h=0$, all five faces at $d$ have length at most four and avoid $y$.
Each is a 4-face since $J$ is simple and bipartite.
Hence $N_J(d)\subseteq S$, since the two edges joining a common neighbor to $d$ and $y$ are consecutive at that neighbor.
The ten edges from $N_J(d)$ to $W$ occur in pairs at the vertices opposite $d$ on these five faces.
Thus $|N_J(N_J(d))\cap W|\le5$, contrary to the preceding strict inequality for $R=N_J(d)$.

Hence $G[P\cup W]$ contains a 4-cycle.
If $s=0$, this graph is connected.
If $s=1$, each component $C$ has $b_G(C)=3(|V(C)\cap P|-|V(C)\cap W|)$, and these numbers sum to nine.
A component containing a 4-cycle requires at least six, so there is at most one other component, a single vertex.
As the cut is a matching, at least three cut edges have an end in the component containing the 4-cycle in either case.
Its order is at most $B$.
Since $G$ is cubic, Claim~\ref{four} gives an upper bound in terms of $k$ on the number of edges with an end within distance $B$ of a 4-cycle.
Any three edges of the cut determine the fourth.
If two distinct such cuts share three edges, the edge boundary of the symmetric difference of their sides consists of the two remaining edges, contrary to 3-edge-connectivity.
\qed

Let $V_0$ consist of all vertices on 4-cycles and all ends of edges in nontrivial cuts of size four.
By Claims~\ref{four} and~\ref{fourcut}, $|V_0|$ is bounded in terms of $k$.

\begin{claim}\label{pentagon}
Let $Y=y_1y_2y_3y_4y_5y_1$ be a 5-face of $G$ at distance greater than $B$ from $V_0$.
Some 2-factor of $G$ contains $Y$ or the 8-cycle along the boundary of the union of $Y$ and an adjacent 5-face.
\end{claim}

\proof
Since $G$ is triangle-free, $Y$ has no chord.
Let $X=V(G)\setminus V(Y)$ and let $x_i$ be the neighbor of $y_i$ in $X$ for $i\in[1,5]$.
The $x_i$ are distinct, since otherwise there is a triangle or a 4-cycle containing a vertex of $Y$.
As $b_G(X)=5$, $G[X]$ is connected.
If $e$ is a bridge of $G[X]$, one component of $G[X]-e$ has at most two edges to $Y$.
It is a single vertex with two neighbors in $Y$, a contradiction.
Thus $G[X]$ is 2-connected, being bridgeless of maximum degree three.
The face of $G[X]$ containing the drawing of $Y$ has a boundary cycle through $x_1,\ldots,x_5$ in this cyclic order, since the edges $x_i y_i$ do not cross.
Both edges of $G[X]$ at each $x_i$ lie on this cycle.
If there is an edge between two of the $x_i$, it joins consecutive vertices in this cyclic order and gives a 4-cycle containing an edge of $Y$.
Hence $U=\{x_1,\ldots,x_5\}$ is independent.
Also, if a vertex of $G[X]$ has three neighbors in $U$, all three edges belong to the same facial cycle, a contradiction.

If $G[X]-U$ has a perfect matching, adding the five edges $x_iy_i$ gives the first conclusion.
Otherwise these edges form a nontrivial cut, as $G[X]$ contains a cycle.
Use the notation preceding Claim~\ref{ordinary} with $a=5$.
By Claim~\ref{count}, each $D_j$ is factor-critical and thus cannot be a tree, since deleting the neighbor of a leaf isolates the leaf.
By~\eqref{side}, $p+s\le2$ and each $a_j$ is five or seven.

Delete the $D_j$ from $G$ to obtain $L$, and let $L_0$ be the component containing $Y$.
Every vertex of $L_0$ is within distance $|P|+|W|\le B$ of $Y$, so $V(L_0)\cap V_0=\varnothing$.
If $s>0$, then $b_G(L_0)\ge5$.
Otherwise, since $L_0$ contains $Y$ and its complement contains $D_1$, the edge boundary of $L_0$ is a nontrivial cut of size four with an end in $V(L_0)\cap V_0$, a contradiction.
The component boundaries of $L$ sum to $\sum_{j=1}^s a_j\le10$.
Another component requires this sum to be at least eight, forcing $s=2$ and $p=0$.
Its boundary is then a multiple of three, since all its external edges have their ends in $P$ on its side and its internal edges join $P$ to $W$.
Thus there is at most one other component, a single vertex.
In particular $G[P\cup W]$ contains no 4-cycle.

Claim~\ref{ordinary} gives $5\ge g\ge8-p-3s-h$, excluding $s=0$ as then $h=0$.
Thus $p\le1$.
If some $a_j=7$, then $s=1,p=0$ and $L=L_0$.
If a vertex sends three edges to $d_j$, it is isolated in $L$, a contradiction.
Thus $h\le3$ and $g\ge2>2p$.
Otherwise every $a_j=5$.
A vertex sending two edges to $d_j$ belongs to $V_0$, since adjoining it to $D_j$ gives a nontrivial cut of size four.
If a vertex sends three edges to $d_j$, adjoining it to $D_j$ gives a cut of size two, a contradiction.
Thus the cubic end of a 2-face can only be the possible singleton outside $L_0$, so $h\le1$.
Again $g-2p\ge8-3(p+s)-h\ge1$.

Since $U$ is independent and the edges at $y$ have distinct other ends, the $g$ faces are 4-faces.
Each edge of $G[P]$ has at most one end in $U$.
If this end is $x_i$, it excludes at most the two faces at $yx_i$.
Since $g>2p$, some such face has neither neighbor of $y$ incident with an edge of $G[P]$.
Its vertex opposite $y$ therefore belongs to $W$.

After renumbering, let $yx_1zx_2y$ be such a face.
When we contract $Y$ to $y$, the edges $yx_1,\ldots,yx_5$ occur in this cyclic order at $y$.
Since this face avoids all $d_j$, it corresponds to the face $y_1x_1zx_2y_2y_1$ of $G$.
As $z$ has no further neighbor in $U$, for $Z=V(Y)\cup\{x_1,x_2,z\}$ the graph $G[Z]$ is an 8-cycle with chord $y_1y_2$.
We seek a perfect matching containing this chord and all six edges in $E_G(Z,V(G)\setminus Z)$.
Each $D_j$ can be contracted along a spanning tree in the region outside the union of these two faces, excluding its boundary.

From $J$ delete $y$, the edges $x_1z,x_2z$ and all edges of $G[P]$.
Add $y_3,y_4,y_5$ and the edges $x_i y_i$ for $i\in[3,5]$.
The resulting graph $F$ lies in the region outside the union of the two 5-faces, with just $x_1,z,x_2,y_3,y_4,y_5$ on its boundary, in this order.
Since neither $x_1$ nor $x_2$ is incident with an edge of $G[P]$, these six vertices have degree one in $F$.
All other vertices have degree at least two since $p\le1$.
The graph $F$ is bipartite with parts $P$ and $Q=W\cup\{d_1,\ldots,d_s,y_3,y_4,y_5\}$ of equal size since $|W|+s=|S|+2$.
The four vertices of degree one in $Q$ have distinct neighbors since $z$ is adjacent to none of $x_3,x_4,x_5$.

Suppose $F$ has no perfect matching.
By Theorem~\ref{thm:Hall} choose a minimal $R_1\subseteq P$ with $|N_1|<|R_1|$, where $N_1=N_F(R_1)$.
Since $|Q\setminus N_1|>|P\setminus R_1|$ and $N_F(Q\setminus N_1)\subseteq P\setminus R_1$, choose likewise a minimal $R_2\subseteq Q\setminus N_1$ with $|N_2|<|R_2|$, where $N_2=N_F(R_2)$.

For $i=1,2$, removing any vertex of $R_i$ shows that $|N_i|=|R_i|-1$ and every vertex of $N_i$ has at least two neighbors in $R_i$.
The graphs $F[R_i\cup N_i]$ are disjoint and each is connected, since otherwise a component gives a smaller choice.
No $N_i$ contains a vertex of degree one in $F$.
In particular $x_3,x_4,x_5\notin R_1$ and $R_1\setminus Z\subseteq S$.
Let $r_i=|R_i\cap Z|$.
In $F[R_i\cup N_i]$, delete the vertices of $R_i\cap Z$, each of degree one in $F$.
Replace each remaining $d_j$ by $D_j$ and each edge incident with $d_j$ by the corresponding edge of $G$.
This gives a connected vertex set $A_i$ in $G-Z$, nonempty since $N_i\ne\varnothing$.

We have $|N_i|-|R_i\setminus Z|=r_i-1$.
The sets represented by $N_1$ have no edges between them.
Every edge at $R_1\setminus Z$ goes to these sets except possibly edges of $G[P]$.
When we add $R_1\setminus Z$, count $-1$ for each of the three edges at each added vertex.
An edge of $G[P]$ contributes $1$ instead of $-1$ if one end is added and $0$ instead of $-2$ if both are added.
The total correction is at most $2p$, so by~\eqref{side}
\begin{equation*}
 b_G(A_1)\le3(r_1-1)+\sum_{1\le j\le s,\,d_j\in N_1}(a_j-3)+2p
 \le3r_1+1 .
\end{equation*}
Thus $r_1\ge1$.
If $r_1=1$, the first inequality forces some $d_j\in N_1$ since $p\le1$ and $b_G(A_1)\ge3$.
Both sides then contain cycles, so $b_G(A_1)=4$.
The unique vertex of $R_1\cap Z$ is $x_1$ or $x_2$ and its edge in $F$ corresponds to a boundary edge of $A_1$.
Thus this vertex belongs to $V_0$, a contradiction.
Hence $r_1=2$.

For each vertex of $R_2\setminus Z$, every edge of $G$ with exactly one end in the set it represents has its other end in $N_2$.
Counting at $N_2$ gives
\begin{equation*}
 b_G(A_2)=3(r_2-1)-\sum_{1\le j\le s,\,d_j\in R_2}(a_j-3)
 -2|E(G[N_2])|.
\end{equation*}
Hence $r_2\ge2$.
If equality holds, we obtain a cut of size three although $A_2$ contains two distinct neighbors of the vertices in $R_2\cap Z$ and its complement contains $Y$.
Thus $r_2\ge3$.
If $z\in R_2$, then some $y_i\in R_2$ for $i\in[3,5]$.
The two disjoint connected graphs above give an $(x_1,x_2)$-path and a $(z,y_i)$-path with alternating ends on the boundary of this region.
Their internal vertices lie off the boundary since the boundary vertices have degree one, a contradiction.
Thus $R_2\cap Z=\{y_3,y_4,y_5\}$.

Now $x_3,x_4,x_5\in N_2$.
If $b_G(A_2)\le4$, then $G[A_2]$ contains a cycle, since a tree gives $b_G(A_2)=|A_2|+2\ge5$.
This gives a nontrivial cut of size four containing $x_3y_3$, contrary to the distance hypothesis.
Both terms subtracted from six are even, so $b_G(A_2)=6$, $N_2$ is independent and $R_2$ contains no $d_j$.
Thus $G[A_2]$ is bipartite with parts $N_2,A_2\cap W$, and all six boundary edges have an end in $N_2$.

The graph $G-A_2$ is connected, since its component containing $Y$ requires at least four boundary edges and any other at least three.
Contract $G-A_2$ to $y^{\prime}$ to obtain $J^{\prime}$.
This graph is 3-edge-connected and bipartite, with $y^{\prime}$ in the same part as $A_2\cap W$.
Since $A_2\subseteq P\cup W$, $G[A_2]$ has no 4-cycle.
Applying Claim~\ref{ordinary} to $J^{\prime}$ with only $y^{\prime}$ specified and no edges deleted gives at least three 2-faces.
Each uses two edges at $y^{\prime}$ since $G[A_2]$ is simple.
No vertex sends three edges to $y^{\prime}$, since $G[A_2]$ is connected and has at least three vertices.
As a double edge at a cubic vertex gives at most one 2-face, the six edges form three double edges, necessarily to $x_3,x_4,x_5$.
These are therefore vertices of degree one in $G[A_2]$.
Removing them gives a nonempty set with boundary size three, hence a single vertex.
It is adjacent to all three of $x_3,x_4,x_5$, a contradiction.

Hence $F$ has a perfect matching containing all six edges at the vertices of degree one.
For each $d_j$, replace the matching edge incident with $d_j$ by the corresponding edge of $G$.
Since $D_j$ is factor-critical, its remaining vertices have a perfect matching.
Adding these matchings and $y_1y_2$ gives a perfect matching of $G$ whose complement contains the 8-cycle on $Z$.
\qed

Since $G$ is cubic and both $B$ and $|V_0|$ are bounded in terms of $k$, so is the number of 5-faces within distance $B$ of $V_0$.
For every other 5-face $Y$, Claim~\ref{pentagon} gives a cycle $C$ of length at most eight in a 2-factor with $V(Y)\subseteq V(C)$.
Since $G$ is connected and $|V(G)|>12$, the edge boundary of $V(C)$ is nonempty.
It is contained in the complementary perfect matching and thus has size at most $|V(C)|\le8$.
By Claim~\ref{small}, the number of such cuts is bounded in terms of $k$.
Every vertex of $Y$ is within distance four of an end of a cut edge, as $C$ has length at most eight.
Since $G$ is cubic and the cut has at most sixteen ends, each such cut corresponds to at most a constant number of 5-faces.
This gives an upper bound on the number of 5-faces depending only on $k$.
The lemma now follows from Claim~\ref{contraction}.
\qed

\section{Proof of Theorem~\ref{mainthm}}\label{sec:proof}

\setcounter{claim}{0}
\proof[\textbf{Proof of Theorem~\ref{mainthm}}]
For $k=1$ we may take $n(1)=1$ by Theorem~\ref{thm:Petersen}.
Let $k\ge2$ and let $n_0(k)$ be as in Lemma~\ref{bounded}.
We first consider a connected planar cubic bridgeless graph $G$ with $\mu(G)<k$.
We split $G$ at cuts of size two and then at nontrivial cuts of size three.

Fix a proper edge coloring of $G$ with three colors by Theorem~\ref{thm:fourcolor}.
For every $X\subseteq V(G)$, the number of edges of any one color in $E_G(X,V(G)\setminus X)$ has the parity of $|X|$, since each color class is a perfect matching.
As $G$ is cubic, $b_G(X)$ has the same parity.
Every cut of size two is minimal since $G$ has no bridge.
Thus its two edges have the same color, and a minimal cut of size three uses all three colors.

At a cut of size two delete the cut edges and join their ends on each side by a new edge of their color.
The ends are distinct, since otherwise the third edge at a common end is a bridge.
The new edge can be drawn along a path through the other side.
A cycle containing one cut edge contains both and gives a cycle through each new edge.
All cycles avoiding the cut edges are unchanged.
Thus both graphs are planar, cubic and bridgeless, and the resulting edge colorings are proper.
Repeat until the $t$ resulting graphs are 3-edge-connected.

The 2-factor formed by the two colors absent from the cut is unchanged by the split.
In each of the other two 2-factors, the cycle containing both cut edges splits into two.
Thus the sum of the three cycle counts increases by two at each split, so $3t\le 3(k-1)+2(t-1)$.
Moreover a perfect matching on either side can be extended on rejoining by taking a color class on the other side so that both use the new edges or neither does.
In the first case replace the new edges by the cut edges, so the resulting 2-factor is the union of the two original 2-factors.
In the second take the union of the matchings.
The two cycles containing the new edges then become one, and all other cycles are unchanged.
Hence $t\le3k-5$ and $\mu(F)<k$ for each resulting graph $F$.
If $F$ has parallel edges $uv$, then $b_F(\{u,v\})\le2$, so $|V(F)|=2$.
We may assume $F$ is simple.

At each nontrivial cut of size three contract each side in a separate copy.
The cut is minimal.
If two cut edges have a common end, the third edge at that vertex and the remaining cut edge form a cut of size two, contrary to 3-edge-connectivity.
Thus the cut is a matching.
Both graphs are simple, planar, cubic and 3-edge-connected.
Since the three cut edges have distinct colors, the original edge coloring is proper on both graphs.
Repeat until no such cut remains.
The order decreases at every split.

Starting with a tree on the single vertex $F$, replace the vertex at each split by two adjacent vertices representing the new graphs.
The new tree edge corresponds to the two contracted vertices, whose edge ends are paired by color.
Each old tree edge follows its associated vertex with the same pairing, even if an incident edge belongs to the new cut.
Thus distinct tree edges at a graph correspond to distinct vertices.
Denote the final tree by $\mathcal T$.

To rejoin graphs delete the corresponding vertices and join paired edge ends.
Starting with any edge, follow the pairings in both directions.
Since the graphs have no loops, the corresponding walk in $\mathcal T$ never immediately reverses direction.
Since $\mathcal T$ is a tree, in each direction we eventually reach a vertex that is not deleted.
The pairings preserve color and determine the ends of each resulting edge, so the result is independent of the order of the joins.
Each join preserves connectivity and the coloring.
Indeed, a connected cubic graph with such a coloring has no bridge by parity, so deleting one vertex cannot disconnect it.

Let $M$ and $M^{\prime}$ be perfect matchings of $H$ and $H^{\prime}$, respectively, using the same color at the vertices to be deleted.
They give a perfect matching of the joined graph.
The cycles of $H-M$ and $H^{\prime}-M^{\prime}$ through these vertices become one, and all other cycles are unchanged.
Thus $c(H-M)-1$ is additive under these joins.
At each vertex of the joined graph, the color of the matching edge is unchanged.
Let $H$ be the graph obtained by joining the graphs in a subtree of $\mathcal T$.
By adding one graph at a time with the required color class, we can extend any perfect matching $M$ of $H$ to a perfect matching $M^*$ of $F$ with $c(F-M^*)\ge c(H-M)$.
In particular $\mu(H)<k$ for each $H\in V(\mathcal T)$, so $d_{\mathcal T}(H)\le |V(H)|\le n_0(k)$ by Lemma~\ref{bounded}.

Let $H_1,\ldots,H_m$ be the internal vertices in order on a path in $\mathcal T$, where $m\ge1$.
Let $a_i,b_i$ in $H_i$ correspond to the preceding and following tree edges, respectively.
For consecutive graphs $H_i,\ldots,H_j$ joined along the path, a perfect matching gives the pair $(p,q)$ if it uses colors $p,q$ at $a_i,b_j$, respectively.
Each pair $(p,p)$ is available by taking a color class.

\begin{claim}\label{flat}
If $H_i\ne K_4$, then $H_i$ has three perfect matchings, at least one of them separating, such that at each of $a_i$ and $b_i$ the three matching edges have distinct colors.
\end{claim}

\proof
Let $e,e^{\prime}\in E(H_i)$ and suppose every perfect matching containing $e$ contains $e^{\prime}$.
We show the converse.
We may assume $e\ne e^{\prime}$, so the edges are disjoint since a color class contains $e$.
Let $A$ be the set of ends of $e$.
Then $b_{H_i}(A)=4$ and $H_i-A-e^{\prime}$ has no perfect matching.
Every cut of size three in $H_i$ isolates a vertex, since one side is a tree and hence a single vertex.
By Lemma~\ref{equality} with $F=\{e^{\prime}\}$, adjoining $A$ to the smaller part gives two parts of equal size, one with only $e$ as an internal edge and the other with only $e^{\prime}$.
Every perfect matching uses equally many internal edges in the two parts, proving the converse.

Since $H_i$ has at least six vertices, it has a separating perfect matching by Diwan~\cite{Diwan2002}.
Let it give $(p,q)$.
If $p=q$, take the other two color classes.
Now suppose $p\ne q$ and let $r$ be the third color.
If $(q,p)$ is available, take a matching giving this pair and the color class $r$.

Suppose $(q,p)$ is unavailable.
If every perfect matching using $q$ at $a_i$ also uses $q$ at $b_i$, the converse just proved excludes $(p,q)$.
Thus $(q,r)$ is available.
Similarly, using $p$ at $b_i$ cannot force $p$ at $a_i$, so $(r,p)$ is available.
The three pairs are then $(p,q),(q,r),(r,p)$.
\qed

\begin{claim}\label{growth}
Joining any four consecutive graphs $H_j,\ldots,H_{j+3}$ gives a graph with three perfect matchings, at least one of them separating, such that at each of $a_j$ and $b_{j+3}$ the three matching edges have distinct colors.
\end{claim}

\proof
Extend a perfect matching giving $(p,q)$ on any consecutive part by taking the color class $p$ on each graph to the left and $q$ on each graph to the right.
The pair is unchanged and a separating matching remains separating.
Thus by Claim~\ref{flat} we need only consider four copies of $K_4$.
Let $\lambda_i$ be the color of $a_i b_i$ for $i\in[j,j+3]$.
For each $i\in[j,j+2]$, joining $H_i,H_{i+1}$ gives a triangular prism.
Its three new edges form a perfect matching giving $(\lambda_i,\lambda_{i+1})$.
Deleting these edges gives two disjoint triangles.

Since there are only three colors, choose $u<v$ in $[j,j+3]$ with $\lambda_u=\lambda_v$ and $v-u$ minimum.
For each $i\in[u,v-1]$ independently extend the prism matching to the four joined graphs.
This gives $v-u$ separating perfect matchings.
Since $v-u$ is minimum, the colors $\lambda_u,\ldots,\lambda_{v-1}$ are distinct.
They occur at the other end in the order $\lambda_{u+1},\ldots,\lambda_v$, a cyclic shift since $\lambda_v=\lambda_u$.
Take the color class of each unused color to complete the three matchings.
\qed

Group the internal vertices of the path into consecutive groups of four, with at most three vertices left over.
Use Claim~\ref{growth} on each group and the three color classes on each remaining graph.
At each join pair the three matchings by their colors at the vertices to be deleted.
This uses each matching once and preserves all three colors at each remaining end.
Extend the resulting matchings independently to perfect matchings $M_1,M_2,M_3$ of $F$.
Each full group gives at least one separating matching.
Since $c(H-M)-1$ is additive under joins, we obtain
\begin{equation*}
 \lfloor m/4\rfloor\le\sum_{i=1}^3\bigl(c(F-M_i)-1\bigr)
 \le3(\mu(F)-1)\le3(k-2).
\end{equation*}
Thus $m\le12(k-2)+3$.
The path has length $m+1$, so the diameter is at most $12(k-2)+4$, also for trees of order at most two.

As the maximum degree is at most $n_0(k)$, the order of $\mathcal T$ is bounded in terms of $k$.
For simple $F$ we have $|V(F)|\le n_0(k)|V(\mathcal T)|$, and the other graphs have order two.
The orders of the $t\le3k-5$ graphs add to $|V(G)|$.
Thus $|V(G)|\le N(k)$ for some integer $N(k)$.

For disconnected $G$, $\mu(G)$ is the sum of the values of $\mu$ over its components, since perfect matchings can be chosen independently in each.
If $\mu(G)<k$, then $c(G)\le\mu(G)\le k-1$ and each component has order at most $N(k)$.
Hence $n(k)=(k-1)N(k)+1$ suffices.
\qed

\section*{Declaration on the use of generative AI}
We used ChatGPT to help develop and refine the proofs, check the arguments and calculations, and revise the exposition.

\end{document}